\documentclass[reqno,11pt]{amsart}
\usepackage{amsmath,amssymb,amsfonts,mathrsfs,bm}
\usepackage{xcolor,graphicx}
\usepackage[numbers,sort&compress]{natbib}
\usepackage[unicode,breaklinks=true,colorlinks=true]{hyperref}
\hypersetup{citecolor=[HTML]{006666},linkcolor=[HTML]{8B0000},urlcolor=[HTML]{800000}}
\newtheorem{thm}{Theorem}[section]
\newtheorem{lemma}[thm]{Lemma}

\theoremstyle{remark}
\newtheorem{rem}[thm]{Remark}
\numberwithin{equation}{section}
\newcounter{codeline}
\newcommand{\R}{\mathbb R}
\newcommand{\D}{\mathcal D}
\newcommand{\ed}{\mathrel{\overset{\mathrm{def}}{=}}}
\newcommand{\dd}{\,\mathrm d}
\newcommand{\q}{\quad}
\def\be{\begin{equation}}
\def\ee{\end{equation}}
\def\l{\label}

\def\p{\partial}
\def\f{\frac}

\def\q{\quad}

\allowdisplaybreaks[4]

\def\bm{\boldsymbol}

\def\ba{\begin{equation}\begin{aligned}}
\def\ea{\end{aligned}\end{equation}}
\def\bn{\[\begin{aligned}}
\def\en{\end{aligned}\]}
\def\l{\label}
\def\ed{\buildrel\hbox{\footnotesize def}\over =}

\def\p{\partial}
\allowdisplaybreaks[2]
\begin{document}
\title[Linear growth in steady pipe flow]{Sharpness of the sublinear growth condition for steady Navier--Stokes flow in a circular pipe}

\author[Z. Li]{Zijin Li}
\address[Z. Li]
{School of Mathematics and Statistics, Nanjing University of Information Science and Technology, Nanjing
	210044, China}
\email{zijinli@nuist.edu.cn}

\author[L. Zhu]{Lu Zhu}
\address[L. Zhu]
{School of Mathematics, Hohai University, Nanjing
	211100, China}
\email{zhulu@hhu.edu.cn}

\date{}
\begin{abstract}
We construct a smooth, axisymmetric, swirl-free steady Navier--Stokes flow in an infinite circular pipe satisfying both the Navier--Hodge--Lions and total Navier-slip boundary conditions. The construction uses a shooting argument and scaling. The velocity gradient grows linearly at infinity, showing that the sublinear power-growth threshold in the Liouville theorem of Li, Pan and Yang is sharp. Meanwhile, a weighted identity shows that axially affine flows under the corresponding condition in a planar strip are constant. This contrast reveals a fundamental geometric difference between planar and 3D flows, even for the swirl-free axisymmetric case. Finally, we rule out axial velocities that are polynomials in $z$ of degree greater than one under the same flow and boundary conditions.
\end{abstract}
\maketitle
\tableofcontents

\section{Introduction}
We consider the steady motion of a viscous incompressible fluid in an infinitely long circular pipe. With the kinematic viscosity normalized to one, the velocity $\bm{u}$ and the pressure $p$ satisfy
\be\l{ns}
 \left\{
 \begin{aligned}
  &(\bm{u}\cdot\nabla)\bm{u}+\nabla p-\Delta\bm{u}=0,\\
  &\nabla\cdot\bm{u}=0
 \end{aligned}
 \right.
 \qquad\text{in }\D .
\ee
Here $\D$ is the unit pipe
\[
 \D\ed \{(x_h,z)\in\R^2\times\R:\ |x_h|<1\},
\]
We write $x_h\ed(x_1,x_2)$ and take the $x_3$-axis to be the pipe axis. In cylindrical coordinates $(r,\theta,z)$, the radial coordinate $r\ed |x_h|=\sqrt{x_1^2+x_2^2}$ is the distance to the pipe axis, $\theta$ is the azimuthal angle, and $z\ed x_3$ is the signed coordinate along the axis.

On the lateral boundary we impose the Navier--Hodge--Lions condition
\be\l{bc}
 \left\{
 \begin{aligned}
  &(\nabla\times\bm{u})\times\bm{n}=0,\\
  &\bm{u}\cdot\bm{n}=0
 \end{aligned}
 \right.
 \qquad\text{on }\partial\D ,
\ee
where $\bm{n}$ is the outward unit normal. Incompressibility and the impermeability of the wall imply that the flux
\[
 \Phi\ed \int_{|x_h|<1}u_z(x_h,z)\dd x_h
\]
is the same on every cross-section.

The classical Leray problem asks for steady flows with prescribed flux and prescribed far-field profiles in unbounded channels and pipes \cite{Am,Ga}. For the stress-based Navier-slip condition, recent work treats the Leray problem in distorted pipes \cite{LPYp}, uniqueness at small flux in straight pipes \cite{LLZ}, and uniform structural stability of axisymmetric Poiseuille flow \cite{WXn}. For a straight circular pipe with the no-slip boundary condition, recently Sha, Wang and Xie~\cite[Theorem~1.1]{SWX} proved that every bounded smooth axisymmetric steady flow with $u_z\ge0$ coincides with the Hagen--Poiseuille flow of the same flux, with no restriction on the size of the flux. In planar channels, existence at prescribed flux has been studied under slip \cite{Mu} and no-slip \cite{LS} boundary conditions. In a horizontally periodic strip, vanishing-viscosity limits at fixed flux have been obtained for forced steady flows with total Navier slip \cite{ST}. Related Liouville theorems concern slabs with no-slip or periodic boundary conditions \cite{Ts} and Taylor--Couette--Poiseuille flow between concentric cylinders \cite{KTWa}. Work on the exterior of an infinite cylinder includes vorticity decay for axially periodic swirl-free flows \cite{KTWe} and the construction of forced steady axisymmetric flows under suction \cite{Hi}. In the time-dependent setting, the Navier--Hodge--Lions condition \eqref{bc} has been used to establish global well-posedness for swirl-free axisymmetric flows in a circular pipe \cite{Abe}.

For the boundary condition \eqref{bc}, Li, Pan and Yang~\cite{LPY} proved a Liouville theorem for smooth three-dimensional flows without any symmetry assumption. Their theorem (Theorem~1.5 in the preprint) states that if
\be\l{sub}
 |\nabla\bm{u}(x_h,z)|\le C|z|^\beta
 \qquad\text{for some } C>0 \text{ and } 0<\beta<1,
\ee
then the velocity is the constant axial flow $\bm{u}=\frac{\Phi}{\pi}\bm{e}_z$.

If the sublinear growth condition \eqref{sub} is not satisfied, Li, Pan and Yang give an exponentially growing example in \cite[Remark~1.4]{LPY}:
\[
 \bm{u}=-\cosh(\alpha z)J_1(\alpha r)\bm{e}_r
         +\sinh(\alpha z)J_0(\alpha r)\bm{e}_z,\qquad
 p=-\frac{1}{2}|\bm{u}|^2 .
\]
Here $J_0$ and $J_1$ are Bessel functions of the first kind, and $\alpha$ is the first positive zero of $J_1$. Although introduced for the total Navier-slip condition, this flow also satisfies \eqref{bc}: $J_1(\alpha)=0$ gives impermeability, and $J_0'=-J_1$ gives $\nabla\times\bm{u}=0$. Its velocity gradient grows exponentially in $|z|$, leaving open the sharpness of the exponent in \eqref{sub}.

We construct a solution at the linear endpoint of \eqref{sub}.

\begin{thm}\l{main}
There is a smooth axisymmetric solution $(\bm{u},p)$ of \eqref{ns}--\eqref{bc} with zero swirl and zero flux such that, for some $c,C>0$,
\be\l{gr}
 c|z|\ \le\ \sup_{|x_h|<1}|\nabla \bm{u}(x_h,z)|\ \le\ C(1+|z|)
 \qquad (z\in\R).
\ee
Its radial velocity is positive throughout $0<r<1$, and its axial velocity is linear in $z$.
\end{thm}

At zero flux, the Liouville conclusion would force the velocity to vanish. The positive radial velocity in Theorem~\ref{main} shows that rigidity already fails at the linear growth rate in this setting. The radial diffusion term is essential to the construction. The same endpoint conditions on the reduced profiles give a different wall term in a planar strip, where every axially affine solution under the corresponding slip condition is a constant parallel flow. We explain this difference in Section~\ref{strip}. In the circular pipe, Theorem~\ref{poly} shows that the axial velocity of a smooth axisymmetric, swirl-free flow that is polynomial in $z$ has degree at most one.

\begin{rem}[Total Navier-slip condition]
The solution constructed in Theorem~\ref{main} also satisfies the total Navier-slip condition. This condition imposes impermeability and zero tangential viscous stress, namely
\[
 \bm u\cdot\bm n=0,\qquad
 \bigl[(\nabla\bm u+(\nabla\bm u)^{\mathsf T})\bm n\bigr]_\tau=0
 \qquad\text{on }\partial\D,
\]
where $\bm v_\tau\ed\bm v-(\bm v\cdot\bm n)\bm n$ is the tangential projection. See \cite[condition (NSB) and Eq.~(1.5) in the preprint]{LPY}.
For the constructed flow \eqref{ans}, $\bm n=\bm e_r$ on the wall and $\bm u\cdot\bm n=f(1)=0$ by \eqref{wall}. The two tangential components are
\bn
 \bigl[(\nabla\bm u+(\nabla\bm u)^{\mathsf T})\bm n\bigr]\cdot\bm e_\theta
 &=\left.\left(\partial_r u_\theta-\frac{u_\theta}{r}\right)\right|_{r=1}=0,\\
 \bigl[(\nabla\bm u+(\nabla\bm u)^{\mathsf T})\bm n\bigr]\cdot\bm e_z
 &=\left.(\partial_r u_z+\partial_z u_r)\right|_{r=1}=zg'(1)=0.
\en
Here we used axisymmetry, $u_\theta=0$, and \eqref{wall}.

The example also shows the sharpness of the sublinear bound on $u_z$ in the total-slip classification of \cite[Theorem~1.3(I) and condition (1.9) in the preprint]{LPY}. Indeed, $u_\theta=0$ is independent of $z$, and
\[
 |u_r|\le Cr,\qquad |\omega_\theta|=|zg'(r)|\le C|z|.
\]
The first estimate follows from regularity at the axis, and the second from smoothness of $g$ up to the wall. These bounds give the radial velocity and azimuthal vorticity estimates of (1.9) with any $0<\gamma_0<\alpha$ and with $M_0=1$. The axial velocity $u_z=zg(r)$ has linear growth because $g\not\equiv0$. The helical flows in that theorem have zero radial velocity, whereas Theorem~\ref{main} gives $u_r>0$ for $0<r<1$.
\end{rem}

\smallskip
\noindent\textit{Outline of the paper.}
Section~\ref{proof} reduces the construction to a radial system and proves Theorem~\ref{main} by shooting and scaling. Section~\ref{Sec3} computes the radial profiles and describes the streamlines. Section~\ref{strip} compares the planar strip with the circular pipe through weighted integral identities. Section~\ref{powers} proves the restriction on the degree of a polynomial axial velocity. Appendix~\ref{code} gives the Mathematica code for the numerical shooting.

\section{Proof of Theorem~\getrefnumber{main}}\l{proof}
We seek a particular solution of the form
\be\l{ans}
 \bm{u}\ed f(r)\bm{e}_r+z g(r)\bm{e}_z,\qquad p=p(r,z),
\ee
where $f$ and $g$ are smooth functions of $r$.

\subsection{Reformulation of the Problem}

For an axisymmetric flow without swirl, the cylindrical velocity components and the pressure are independent of $\theta$, and the azimuthal velocity vanishes. Thus
\be\l{solf}
 \bm{u}=u_r(r,z)\bm{e}_r+u_z(r,z)\bm{e}_z,\qquad p=p(r,z).
\ee
In these coordinates, the radial and axial momentum equations and the incompressibility condition in \eqref{ns} take the form
\be\l{cyl}
 \left\{
 \begin{aligned}
& u_r\partial_r u_r+u_z\partial_z u_r+\partial_r p
=\left(\partial_r^2+\frac{1}{r}\partial_r -\frac{1}{r^2}+\partial_z^2\right)u_r,\\
& u_r\partial_r u_z+u_z\partial_z u_z+\partial_z p
=\left(\partial_r^2+\frac{1}{r}\partial_r+\partial_z^2\right)u_z,\\
& \frac{1}{r}\partial_r(ru_r)+\partial_z u_z=0 .
 \end{aligned}
 \right.
\ee
Here $0<r<1$ and $z\in\R$. The boundary condition \eqref{bc} is rewritten by
\be\l{bcc}
u_r=0,\q \p_ru_z=0,\q\text{on}\q r=1\,.
\ee

We now specialize \eqref{cyl} to the velocity field \eqref{ans}. Substituting 
\[
u_r=f(r),\q\text{and}\q u_z=zg(r)
\] 
into \eqref{cyl}$_3$ gives 
\be\l{divg}
(rf)'=-rg.
\ee
Since $rf$ vanishes on the axis, we have
\be\l{div}
 f(r)=-\frac{1}{r}\int_0^r s g(s)\dd s .
\ee
The radial convection term $u_r\partial_r u_r+u_z\partial_z u_r$ equals $ff'$, and the radial component of the vector Laplacian is
\[
 f''+\frac{f'}{r}-\frac{f}{r^2}=\left(f'+\frac{f}{r}\right)'=-g'.
\]
Thus one can rewrite \eqref{cyl}$_1$  by 
\[
\partial_r p=-g'-ff',
\] 
which indicates 
\be\l{ep}
p=-g-\frac{f^2}{2}+B(z),
\ee
where $B(z)$ is a function of $z$ to be determined. In the axial equation \eqref{cyl}$_2$ the convection term is $f\,\partial_r(zg)+zg\,\partial_z(zg)=z(fg'+g^2)$, whereas the diffusion term is $z\left(g''+\frac{g'}{r}\right)$. Consequently, \eqref{cyl}$_2$ is rewritten by
\be\l{dbz}
 B'(z)=z\left[g''+\left(\frac{1}{r}-f\right)g'-g^2\right].
\ee
Taking $z=1$ in \eqref{dbz}, we see that the bracket equals $B'(1)$ for every $r$. Set $C_0\ed -B'(1)$. Then $B'(z)=-C_0z$ and $\partial_z^2p=-C_0$. Thus we infer from \eqref{divg}--\eqref{ep}--\eqref{dbz} that
\be\l{ode}
 \left\{
 \begin{aligned}
 & f'+\frac{f}{r}=-g,\\
 & g''+\left(\frac{1}{r}-f\right)g'=g^2-C_0,\\
 & p=-g-\frac{1}{2}f^2-\frac{1}{2}C_0 z^2.
 \end{aligned}
 \right.
\ee
Here the pressure $p$ is determined up to an additive constant. At $r=1$, the unit outer norm $\bm{n}$ on $\p\D$ equals $\bm{e}_r$ and $\nabla\times \bm{u}=-zg'\bm{e}_\theta$, so \eqref{bc} for all $z$ is equivalent to
\be\l{wall}
 f(1)=g'(1)=0 .
\ee
Also, by the smoothness of $\bm{u}$, we must insist that
\be\l{smo}
 f(0)=g'(0)=0 .
\ee

At this stage, the constants $a\ed g(0)$ and $C_0=-\partial_z^2p$ remain undetermined. We shall choose them so that the resulting solution satisfies both wall conditions in \eqref{wall}.

Multiplying the second equation in \eqref{ode} by $r$ gives 
\be\l{e0}
(rg')'=r(fg'+g^2-C_0).
\ee
Moreover, since $(rfg)'=(rf)'g+(rf)g'$, one deduce from the divergence-free condition \eqref{divg} that
\be\l{e1}
(rfg)'=-rg^2+rfg'.
\ee
Subtracting \eqref{e1} from \eqref{e0} and integrating from the axis give
\be\l{id}
 g'(r)=f(r)g(r)-\frac{1}{2} C_0 r+\frac{2}{r}\int_0^r s g^2(s)\dd s .
\ee
Using \eqref{div} and \eqref{id}, by rescaling the interval $[0,r]$ to $[0,1]$ gives the nonsingular formulas
\be\l{ax}
\left\{
\begin{aligned}
 f(r)&=-r\int_0^1 s g(rs)\dd s,\\
 g'(r)&=r\left(-\frac{C_0}{2}+\int_0^1 s\left(2g^2(rs)-g(r)g(rs)\right)\dd s\right).
\end{aligned}
\right.
\ee
Noticing that by the regularity condition \eqref{smo}, the derivation of \eqref{ax} from \eqref{ode}$_{1,2}$ is reversible. Hence, given a solution of \eqref{ax}, the form \eqref{solf} yields a particular solution of the stationary Navier–Stokes equations.

In particular, direct calculation shows
\ba\l{ini}
 f'(0)&=\lim_{r\to0_+}\f{f(r)}{r}=-\int_0^1sa\dd s=-\frac{a}{2},\\
 g''(0)&=\lim_{r\to0_+}\f{g'(r)}{r}=-\f{C_0}{2}+\lim_{r\to0_+}\int_0^1s\left(2g^2(rs)-g(r)g(rs)\right)\dd s=\frac{a^2-C_0}{2} .
\ea

\subsection{The boundary condition and the shooting argument}

In the following, we will show that the parameters $a$ and $C_0$ can be chosen so that the resulting solution satisfies the boundary conditions \eqref{wall}. Our method is a combination of a \emph{shooting argument} with a \emph{scaling technique}. A shooting argument yields that $f$ and $g'$ can vanish at a common radius $r_0>0$,  while a scaling technique will normalize $r_0$ to $1$. Therefore the boundary condition \eqref{wall} is satisfied. 

To do this, we first require the following lemma on the existence and continuous dependence on the initial value $a=g(0)$ of the solution to system \eqref{ax}:
\begin{lemma}\l{dep}
Fix $C_0$ and $a_0$, let $(f,g)$ be a solution of \eqref{ax} with the regularity condition \eqref{smo}. Then there exists a unique regular solution near $r=0$ with $g(0)=a_0$. Both $g$ and $\frac{f}{r}$ are analytic functions of $r^2$ near the axis. If this solution exists on $[0,L]$, all sufficiently close initial values $a$ give regular solutions on $[0,L]$, and there exists $C_L>0$ that
\[
 \sup_{0\le r\le L}\max\{|f_a-f_{a_0}|,\ |g_a-g_{a_0}|,\ |g'_a-g'_{a_0}|\}
 \le C_L|a-a_0|.
\]
For each fixed $r\in[0,L]$, the three components are real analytic in $a$ near $a_0$.
\end{lemma}
\begin{proof}
First we show the local existence of \eqref{ax}. For each $a$, we define $T_a\colon C[0,d]\to C[0,d]$ by
\be\l{dta}
 (T_a v)(r)\ed a+\int_0^r s\left[-\frac{C_0}{2}
 +\int_0^1 t\Bigl(2v^2(st)-v(s)v(st)\Bigr)\dd t\right]\dd s,
 \qquad 0\le r\le d.
\ee
Thus the second equation in \eqref{ax}, with $g(0)=a$, is equivalent to $g=T_a g$.
Set $M\ed |a_0|+2$ and take $|a-a_0|\le1$, so that $|a|\le M-1$.
Suppose first that $\|v\|_\infty\le M$. For $0\le s\le r\le d$ and $0\le t\le1$, both $s$ and $st$ belong to $[0,d]$. Hence
\[
 \bigl|2v^2(st)-v(s)v(st)\bigr|
 \le 2|v^2(st)|+|v(s)|\,|v(st)|\le 3M^2.
\]
Substituting this bound in \eqref{dta} yields
\[
 \begin{aligned}
 |(T_a v)(r)|
 &\le |a|+\int_0^r s\left(\frac{|C_0|}{2}
                  +3M^2\int_0^1 t\dd t\right)\dd s\\
 &=|a|+\frac{r^2}{4}\bigl(|C_0|+3M^2\bigr).
 \end{aligned}
\]
Taking the supremum over $0\le r\le d$, we obtain
\be\l{ee1}
 \|T_a v\|_\infty\le |a|+\frac{d^2}{4}\bigl(|C_0|+3M^2\bigr).
\ee

Now let $\|v\|_\infty,\|w\|_\infty\le M$. Direct calculation shows
\[
 |v^2(st)-w^2(st)|
 =|v(st)-w(st)|\,|v(st)+w(st)|\le 2M\|v-w\|_\infty.
\]
For the mixed product, adding and subtracting $w(s)v(st)$ gives
\[
 \begin{aligned}
 |v(s)v(st)-w(s)w(st)|
 &\le |v(s)-w(s)|\,|v(st)|+|w(s)|\,|v(st)-w(st)|\\
 &\le 2M\|v-w\|_\infty.
 \end{aligned}
\]
When we subtract $T_a w$ from $T_a v$, the terms involving $a$ and $C_0$ cancel. The difference of squares occurs with coefficient two, so the last two bounds give
\[
 \begin{aligned}
 |(T_a v)(r)-(T_a w)(r)|
 &\le (4M+2M)\|v-w\|_\infty\int_0^r s\left(\int_0^1 t\dd t\right)\dd s\\
 &=\frac{3}{2}Mr^2\|v-w\|_\infty.
 \end{aligned}
\]
Taking the supremum again yields
\be\l{ee2}
 \|T_a v-T_a w\|_\infty\le\frac{3}{2}Md^2\|v-w\|_\infty.
\ee
Choose $d>0$ so that $\frac{d^2}{4}(|C_0|+3M^2)\le1$ and $\frac{3}{2}Md^2\le\frac{1}{2}$.
Since $|a|\le M-1$, the estimate \eqref{ee1} shows that $T_a$ maps the closed ball of radius $M$ into itself, whilst \eqref{ee2} shows that $T_a$ is a contraction on this ball, uniformly for $|a-a_0|\le1$. Thus the \emph{Banach fixed point theorem} gives the existence of $g$, and the first line of \eqref{ax} gives $f$. Differentiating $rg'-rfg=\int_0^r s(2g^2-C_0)\dd s$ recovers \eqref{ode}.

To prove local uniqueness, let $(\tilde f,\tilde g)$ be any other regular solution for the same $C_0$ with $\tilde g(0)=a$.
Since $\tilde g$ is continuous at the axis and $|a|\le M-1$, we may choose $0<\delta\le d$ in its interval of existence such that $|\tilde g(r)-a|\le1$ for $0\le r\le\delta$.
Thus $|\tilde g|\le M$ on $[0,\delta]$, and $|g|\le M$ there by construction.
Both solutions satisfy \eqref{ax}. For $r\le\delta$, the formula defining $(T_a v)(r)$ uses only values of $v$ on $[0,r]$.
Hence the restrictions of $g$ and $\tilde g$ to $[0,\delta]$ are fixed points of the same integral operator on $C[0,\delta]$.
Applying \eqref{ee2} on this interval gives
\[
 \|g-\tilde g\|_{C[0,\delta]}
 \le \frac{3}{2}M\delta^2\|g-\tilde g\|_{C[0,\delta]}
 \le \frac{1}{2}\|g-\tilde g\|_{C[0,\delta]}.
\]
It follows that $g=\tilde g$ on $[0,\delta]$. The first equation in \eqref{ax} then gives $f=\tilde f$ on the same interval, proving local uniqueness at the axis.

We next compare the solutions with initial values $a$ and $a_0$, keeping $C_0$ fixed. All supremum norms below are taken on $[0,d]$. By \eqref{dta}, for any fixed $v$ the two operators differ by the constant $T_a v-T_{a_0}v=a-a_0$. Since $g_a=T_a g_a$ and $g_{a_0}=T_{a_0}g_{a_0}$, adding and subtracting $T_a g_{a_0}$ gives
\[
 \begin{aligned}
 g_a-g_{a_0}
 &= T_a g_a-T_{a_0}g_{a_0}\\
 &= \bigl(T_a g_a-T_a g_{a_0}\bigr)
    +\bigl(T_a g_{a_0}-T_{a_0}g_{a_0}\bigr)\\
 &= \bigl(T_a g_a-T_a g_{a_0}\bigr)+(a-a_0).
 \end{aligned}
\]
Both fixed points lie in the closed ball of radius $M$. Thus \eqref{ee2} and the choice of $d$ give
\[
 \|g_a-g_{a_0}\|_\infty
 \le \frac{3}{2}Md^2\|g_a-g_{a_0}\|_\infty+|a-a_0|
 \le \frac{1}{2}\|g_a-g_{a_0}\|_\infty+|a-a_0|.
\]
Moving the norm on the right to the left yields $\|g_a-g_{a_0}\|_\infty\le 2|a-a_0|$.

For $0\le r\le d$, the first equation in \eqref{ax} yields
\[
 \begin{aligned}
 |f_a(r)-f_{a_0}(r)|
 &\le r\int_0^1 s\,|g_a(rs)-g_{a_0}(rs)|\dd s\le \frac{r}{2}\|g_a-g_{a_0}\|_\infty .
 \end{aligned}
\]
For the derivatives, subtract the second equations in \eqref{ax}. The terms involving $C_0$ cancel, giving
\[
 \begin{aligned}
 g'_a(r)-g'_{a_0}(r)
 =r\int_0^1 s\Bigl[&2\bigl(g_a^2(rs)-g_{a_0}^2(rs)\bigr)-\bigl(g_a(r)g_a(rs)-g_{a_0}(r)g_{a_0}(rs)\bigr)\Bigr]\dd s .
 \end{aligned}
\]
For $0\le r\le d$ and $0\le s\le1$, we have $0\le rs\le d$. Since both fixed points lie in the closed ball of radius $M$ in $C[0,d]$, we have $\|g_a\|_\infty,\|g_{a_0}\|_\infty\le M$. Direct calculation shows
\[
 \begin{aligned}
 \bigl|g_a^2(rs)-g_{a_0}^2(rs)\bigr|
 &= |g_a(rs)-g_{a_0}(rs)|\,|g_a(rs)+g_{a_0}(rs)|\\
 &\le \|g_a-g_{a_0}\|_\infty
       \bigl(|g_a(rs)|+|g_{a_0}(rs)|\bigr)\\
 &\le \|g_a-g_{a_0}\|_\infty
       \bigl(\|g_a\|_\infty+\|g_{a_0}\|_\infty\bigr)\\
 &\le 2M\|g_a-g_{a_0}\|_\infty .
 \end{aligned}
\]
For the mixed product, adding and subtracting $g_{a_0}(r)g_a(rs)$ gives
\[
 \begin{aligned}
 &\bigl|g_a(r)g_a(rs)-g_{a_0}(r)g_{a_0}(rs)\bigr|\\
 &\qquad\le |g_a(r)-g_{a_0}(r)|\,|g_a(rs)|
       +|g_{a_0}(r)|\,|g_a(rs)-g_{a_0}(rs)|\\
 &\qquad\le 2M\|g_a-g_{a_0}\|_\infty .
 \end{aligned}
\]
Consequently,
\[
 |g'_a(r)-g'_{a_0}(r)|
 \le r(4M+2M)\|g_a-g_{a_0}\|_\infty\int_0^1 s\dd s
 =3Mr\|g_a-g_{a_0}\|_\infty .
\]
Taking the supremum over $0\le r\le d$ in the two pointwise estimates and using the bound for $g_a-g_{a_0}$, we obtain
\[
 \begin{aligned}
 \|f_a-f_{a_0}\|_\infty
 &\le \frac{d}{2}\|g_a-g_{a_0}\|_\infty\le d|a-a_0|,\\
 \|g'_a-g'_{a_0}\|_\infty
 &\le 3Md\|g_a-g_{a_0}\|_\infty\le 6Md|a-a_0|.
 \end{aligned}
\]

The same iteration works on the complex disks $|a-a_0|\le1$, $|r|\le d$, with the radial integration along a straight segment. Starting with $v=a$, the iterates are jointly holomorphic in the interiors, even in $r$, and uniformly convergent. Their limit is holomorphic and even, as is $\frac{f}{r}$ by \eqref{ax}. Thus $f \bm{e}_r=\left(\frac{f}{r}\right)(x_1,x_2,0)$ and $zg \bm{e}_z$ extend smoothly across the axis.

Take $0<d<L$ inside the disk of convergence. With $h\ed g'$, system \eqref{ode} for the radial profiles becomes
\[
 \left\{
 \begin{aligned}
 f' &= -\frac{f}{r}-g,\\
 g' &= h,\\
 h' &= \left(f-\frac{1}{r}\right)h+g^2-C_0,
 \end{aligned}
 \right.
 \qquad \text{for}\q d\le r\le L.
\]
Write $Y_a\ed(f_a,g_a,h_a)$ and denote the right-hand side by $F(r,Y)$. Since $d>0$ and $F$ is polynomial in $Y$, there is a constant $K$ such that
\[
 |F(r,Y)-F(r,Z)|\le K|Y-Z|
 \qquad\bigl(d\le r\le L,\quad |Y-Y_{a_0}(r)|,\,|Z-Y_{a_0}(r)|\le1\bigr),
\]
also for complex $Y,Z$. The data $Y_a(d)$ are holomorphic in $a$ near $a_0$. Hence, on a sufficiently small disk about $a_0$,
\[
 |Y_a(d)-Y_{a_0}(d)|\le C_d|a-a_0|,\qquad C_d|a-a_0|e^{K(L-d)}<1.
\]
On $[d,L]$, start the Picard iteration at the known solution $Y^{(0)}\ed Y_{a_0}$ and set
\[
 Y^{(n+1)}(r)\ed Y_a(d)+\int_d^r F\bigl(s,Y^{(n)}(s)\bigr)\dd s .
\]
The first increment is $Y^{(1)}(r)-Y^{(0)}(r)=Y_a(d)-Y_{a_0}(d)$. Successive integration of the Lipschitz bound gives, by induction,
\[
 |Y^{(n+1)}(r)-Y^{(n)}(r)|
 \le C_d|a-a_0|\frac{\bigl(K(r-d)\bigr)^n}{n!},\qquad n\ge0.
\]
Indeed, the sum of these bounds is at most $C_d|a-a_0|e^{K(L-d)}<1$, so each iterate remains within distance one of $Y_{a_0}$ and the Lipschitz bound applies at the next step.
The iterates converge uniformly to the solution $Y_a$ on $[d,L]$, with
\[
 \sup_{d\le r\le L}|Y_a(r)-Y_{a_0}(r)|
 \le C_d e^{K(L-d)}|a-a_0|.
\]
Together with the estimate on $[0,d]$, this proves the asserted bound on $[0,L]$. For each fixed $r$, every iterate is holomorphic in $a$, and the convergence is uniform on the parameter disk. Thus $Y_a(r)$ is holomorphic in $a$ there and real analytic on the real interval.
\end{proof}

We now fix $C_0=1$ and use the initial value $a=g(0)$ to find a common zero of $f$ and $g'$ at a finite positive radius.

\begin{lemma}\l{hit}
For $C_0=1$ there exist $a_*\in(-2,-1)$ and $b>0$ such that the regular solution with $g(0)=a_*$ satisfies $f(b)=g'(b)=0$ and
\[
f(r)>0,\quad g'(r)>0\q\text{for any}\q 0<r<b.
\]
\end{lemma}
\begin{proof}
In view of the classical shooting method (see Keller \cite[Ch.~1]{K}), we vary the axis value $a=g(0)$ and integrate outward until one of the positive quantities $f$ and $g'$ first vanishes. For $-2\le a<-1$, substituting $C_0=1$ into \eqref{ini} gives
\[
 f'(0)=-\frac{a}{2}>\frac{1}{2},\qquad
 g''(0)=\frac{a^2-1}{2}>0.
\]
Since $f(0)=g'(0)=0$ by \eqref{smo}, it follows that $f(r)>0$ and $g'(r)>0$ for all sufficiently small $r>0$.

\smallskip\noindent\emph{The endpoint $a=-2$.}
An explicit profile can be found by trying a Gaussian correction to the constant solution $g=1$. Put $g\ed 1+A e^{-\frac{r^2}{4}}$. Integration in \eqref{div} gives
\[
 f=-\frac{r}{2}-\frac{2A}{r}\left(1-e^{-\frac{r^2}{4}}\right),\qquad
 g'=-\frac{Ar}{2}e^{-\frac{r^2}{4}}.
\]
Substituting these expressions and $g''=A\left(\frac{r^2}{4}-\frac{1}{2}\right)e^{-\frac{r^2}{4}}$ into the second equation of \eqref{ode} gives
\[
 g''+\left(\frac{1}{r}-f\right)g'-(g^2-1)=-A(A+3)e^{-\frac{r^2}{4}}.
\]
Thus $A=-3$ gives $g(0)=-2$ and
\[
 g=1-3e^{-\frac{r^2}{4}},\qquad
 g'=\frac{3}{2} r e^{-\frac{r^2}{4}},\qquad
 f=-\frac{r}{2}+\frac{6}{r}\left(1-e^{-\frac{r^2}{4}}\right).
\]
Uniqueness identifies this solution with the regular initial-value solution. Here $g'(r)>0$ at every positive radius. Since $f'(0)=1$ and $f(r)\le-\frac{r}{2}+\frac{6}{r}<0$ for $r>\sqrt{12}$, the first positive zero belongs to $f$ alone.

\smallskip\noindent\emph{Perturbing $a=-1$.}
At $a=-1$ the choice $g\equiv-1$ makes both sides of the second equation in \eqref{ode} zero; \eqref{div} then gives $f=\frac{r}{2}$. Lemma~\ref{dep} permits differentiation in $a$ at this solution. Set $\xi(r)\ed \partial_a g_a(r)|_{a=-1}$. With $r>0$ and $C_0=1$ fixed, we differentiate the second equation in \eqref{ode} with respect to the initial value $a=g_a(0)$ to obtain
\[
 (\partial_a g_a)''+\left(\frac{1}{r}-f_a\right)(\partial_a g_a)'
       -(\partial_a f_a)g_a'=2g_a\,\partial_a g_a .
\]
We now set $a=-1$ and use $g_{-1}\equiv-1$, $g'_{-1}\equiv0$, and $f_{-1}(r)=\frac{r}{2}$. To determine the initial data for $\xi$, fix $r=0$ and vary $a$ near $-1$. The value $g_a(0)=a$ varies with $a$, whereas the radial derivative $g_a'(0)=0$ by \eqref{smo} for every $a$. By the joint analyticity near the axis proved in Lemma~\ref{dep}, we may interchange $\partial_r$ and $\partial_a$. Hence
\[
 \begin{aligned}
 \xi(0)&=\left.\frac{\dd}{\dd a}g_a(0)\right|_{a=-1}
        =\left.\frac{\dd}{\dd a}a\right|_{a=-1}=1,\\
 \xi'(0)&=\left.\partial_r\partial_a g_a(r)\right|_{(r,a)=(0,-1)}
         =\left.\frac{\dd}{\dd a}g_a'(0)\right|_{a=-1}=0.
 \end{aligned}
\]
Thus $\xi$ satisfies
\be\l{var}
 \xi''+\left(\frac{1}{r}-\frac{r}{2}\right)\xi'+2\xi=0,\qquad \xi(0)=1,\quad \xi'(0)=0 .
\ee
Since $\xi$ is even and analytic near the axis, write $\xi(r)=\sum_{n=0}^{\infty}c_n r^{2n}$, with $c_0=\xi(0)=1$. Differentiating term by term gives
\[
 \begin{aligned}
 \xi''+\frac{1}{r}\xi'
 &=\sum_{n=1}^{\infty}\bigl(2n(2n-1)+2n\bigr)c_n r^{2n-2}\\
 &=\sum_{n=1}^{\infty}4n^2c_n r^{2n-2}
  =\sum_{n=0}^{\infty}4(n+1)^2c_{n+1}r^{2n},\\
  \end{aligned}
  \]
  and
  \[
 \begin{aligned}
 -\frac{r}{2}\xi'+2\xi
 &=-\sum_{n=1}^{\infty}n c_n r^{2n}
    +2\sum_{n=0}^{\infty}c_n r^{2n}
  =\sum_{n=0}^{\infty}(2-n)c_n r^{2n}.
 \end{aligned}
\]
By \eqref{var}, the coefficient of $r^{2n}$ in the sum of these two series vanishes. Thus
\[
 4(n+1)^2c_{n+1}+(2-n)c_n=0,\qquad n\ge0.
\]
Taking $n=0,1,2$ in turn gives $4c_1+2c_0=0$, $16c_2+c_1=0$, and $36c_3=0$. Hence $c_1=-\frac{1}{2}$, $c_2=\frac{1}{32}$, and the recurrence gives $c_n=0$ for every $n\ge3$. By uniqueness away from zero,
\[
 \xi(r)=1-\frac{1}{2}r^2+\frac{1}{32}r^4,\qquad
 \xi'(r)=r\left(\frac{r^2}{8}-1\right).
\]
In particular $\xi'$ is negative on $(0,\sqrt8)$ and positive beyond $\sqrt8$. We need its sign at just one radius, where $\xi'(\sqrt{12})=\sqrt{3}$.

Take $a=-1-\varepsilon$ with $\varepsilon>0$ small enough. By Lemma~\ref{dep}, $g_a$ stays uniformly close to $-1$ on $[0,\sqrt{12}]$, hence is strictly negative there. Formula \eqref{div} now gives $f_a(r)>0$ on $(0,\sqrt{12}]$. Analytic dependence at the fixed right endpoint yields
\[
 g_a'(\sqrt{12})=g_{-1}'(\sqrt{12})-\varepsilon\,\xi'(\sqrt{12})
                   +O(\varepsilon^2)<0.
\]
At the axis $g_a''(0)=\frac{a^2-1}{2}>0$, so $g'_a$ starts positive near $0$ and has a first zero before $\sqrt{12}$, while $f_a$ is still positive. Fix such an $\varepsilon\in(0,1)$.

\smallskip\noindent\emph{Finiteness of the first contact.}
Fix $a\in[-2,-1-\varepsilon]$ and take $r>0$ such that $f>0$ and $g'>0$ on $(0,r]$. Since $g(0)=a$ and $g$ is increasing, $g(s)\ge a$ for $0\le s\le r$. Thus $-g(s)\le -a=|a|$. Writing
\[
 g_+(s)\ed\max\{g(s),0\},\qquad g_-(s)\ed\max\{-g(s),0\},
\]
we obtain $0\le g_-(s)\le |a|$. In particular,
\be\l{eg6}
 \int_0^r s g_-(s)\dd s\le |a|\int_0^r s\dd s=\frac{|a|r^2}{2}.
\ee
Substituting $g=g_+-g_-$ into \eqref{div} gives
\[
 rf(r)=\int_0^r s g_-(s)\dd s-\int_0^r s g_+(s)\dd s .
\]
Since $rf(r)>0$, the first integral above exceeds the second. Hence by \eqref{eg6} that
\be\l{eg7}
 0\le \int_0^r s g_+(s)\dd s<\int_0^r s g_-(s)\dd s\le\frac{|a|r^2}{2}.
\ee
Dropping the nonnegative integral of $s g_+(s)$ from the expression for $rf(r)$ and dividing by $r>0$, we also obtain
\be\l{eg8}
 0<f(r)\le\frac{1}{r}\int_0^r s g_-(s)\dd s\le\frac{|a|r}{2}.
\ee
To estimate the integral of $s g^2(s)$, note that $g_+(s)g_-(s)=0$ for every $s$, so $g^2(s)=g_+^2(s)+g_-^2(s)$.
Since $g$ is increasing, $0\le g_+(s)\le g_+(r)$ for $0\le s\le r$. Multiplying by $s g_+(s)\ge0$, integrating, and using the preceding bound \eqref{eg7}, we obtain
\[
 \int_0^r s g_+^2(s)\dd s
 \le g_+(r)\int_0^r s g_+(s)\dd s
 \le \frac{|a|r^2}{2}g_+(r).
\]
For the negative part, $0\le g_-(s)\le |a|$ gives
\[
 \int_0^r s g_-^2(s)\dd s\le a^2\int_0^r s\dd s=\frac{a^2r^2}{2}.
\]
Adding the two estimates yields
\be\l{eg9}
 \int_0^r s g^2(s)\dd s
 =\int_0^r s g_+^2(s)\dd s+\int_0^r s g_-^2(s)\dd s
 \le \frac{r^2}{2}\bigl(a^2+|a|g_+(r)\bigr).
\ee

Fix $L>0$ and consider $0<r\le L$ before the first zero of $f$ or $g'$. Since $f(r)>0$ and $g(r)\le g_+(r)$, the bound \eqref{eg8} gives $f(r)g(r)\le f(r)g_+(r)\le \frac{|a|r}{2}g_+(r)$. Using $C_0=1$ in \eqref{id} and substituting the preceding integral estimate \eqref{eg9}, we obtain
\[
 \begin{aligned}
 g'(r)
 &=f(r)g(r)-\frac{r}{2}+\frac{2}{r}\int_0^r s g^2(s)\dd s\\
 &\le \frac{|a|r}{2}g_+(r)-\frac{r}{2}
      +\frac{2}{r}\cdot\frac{r^2}{2}\bigl(a^2+|a|g_+(r)\bigr)\\
 &=r\left(a^2-\frac{1}{2}\right)+\frac{3|a|r}{2}g_+(r).
 \end{aligned}
\]
Here $|a|\le2$ and $r\le L$, so 
\[
0<g'(r)\le 4L+3L g_+(r)\le 4L(1+g_+(r)).
\]
The positive part $g_+$ is locally absolutely continuous. Its derivative equals $g'$ where $g>0$ and equals zero where $g<0$. Since $g$ is strictly increasing, it has at most one zero on this interval. Thus, for almost everywhere,
\[
 (1+g_+)'\le g'\le 4L(1+g_+).
\]
As $g_+(0)=0$, Gronwall's inequality gives $1+g_+(r)\le e^{4Lr}$. Consequently,
\[
 a\le g(r)\le e^{4Lr}-1,\qquad
 0<f(r)\le\frac{|a|L}{2},\qquad 0<g'(r)\le4L e^{4Lr}.
\]
These bounds exclude blow-up at any finite positive radius before the first zero: the first-order system for $(f,g,g')$ is regular there, and its continuation theorem extends every bounded solution.

We now show that for each $a\in[-2,-1-\varepsilon]$ there is a finite first radius $b>0$ at which $f(b)=0$ or $g'(b)=0$. Suppose, for contradiction, that $f(r)>0$ and $g'(r)>0$ for every positive $r$ in the maximal interval of existence. Since both $f$ and $g'$ are positive near the axis for $r>0$, the preceding continuation estimate then shows that the solution exists for all $r>0$.

First, $f>0$ forces the increasing function $g$ to have a finite non-positive limit. To see this, suppose $g(r_1)>0$ for some $r_1>0$. Then $g(s)\ge g(r_1)$ for $s\ge r_1$, so for $r\ge r_1$,
\[
 -rf(r)=\int_0^r s g(s)\dd s
 \ge \int_0^{r_1}s g(s)\dd s+\frac{g(r_1)}{2}(r^2-r_1^2).
\]
The right-hand side tends to $+\infty$, whereas $-rf(r)<0$ by assumption. Hence
\be\l{gbd}
 a\le g(r)\le0\qquad(r\ge0).
\ee
By monotonicity, $g(r)\to\ell$ for some $\ell\in[a,0]$.

To identify $\ell$, we divide \eqref{div} and \eqref{id} by $r$. For each $0<s\le1$, $g(rs)\to\ell$ as $r\to\infty$. Since $|g|\le |a|$, the dominated convergence theorem gives
\[
 \frac{f(r)}{r}=-\int_0^1 s g(rs)\dd s\rightarrow -\frac{\ell}{2},
 \qquad
 \frac{2}{r^2}\int_0^r s g^2(s)\dd s
 =2\int_0^1 s g^2(rs)\dd s\rightarrow \ell^2 .
\]
Substituting these limits into \eqref{id} with $C_0=1$, we obtain
\be\l{glim}
 \frac{g'(r)}{r}
 =\frac{f(r)}{r}g(r)-\frac{1}{2}+\frac{2}{r^2}\int_0^r s g^2(s)\dd s
 \rightarrow \frac{\ell^2-1}{2},\q\text{as}\q r\to\infty.
\ee
Since $g'>0$, the limit in \eqref{glim} is non-negative. If it were positive, \eqref{glim} would give $\frac{g'(s)}{s}\ge\frac{\ell^2-1}{4}>0$ for all $s\ge R$, for some $R>0$. Thus for $r\ge R$,
\[
 g(r)=g(R)+\int_R^r g'(s)\dd s
 \ge g(R)+\frac{\ell^2-1}{8}(r^2-R^2)\rightarrow+\infty
 \qquad\text{as }r\to\infty.
\]
This contradicts the upper bound $g(r)\le0$ in \eqref{gbd}. Hence the limit in \eqref{glim} is zero, so $\ell^2=1$. Since $\ell\le0$, we conclude that $\ell=-1$.

Finally, $g'>0$ gives $g(r)<-1$ at every finite radius. It follows from \eqref{e0} that $(rg')'=r(fg'+g^2-1)>0$. In particular, $s g'(s)\ge r_0 g'(r_0)>0$ for $s\ge r_0>0$. Integrating this lower bound yields
\[
 g(r)-g(r_0)\ge r_0 g'(r_0)\int_{r_0}^r\frac{\dd s}{s}
 =r_0 g'(r_0)\log\big(\frac{r}{r_0}\big)\rightarrow+\infty,
\]
contradicting $g(r)\to-1$. This proves that every parameter has a finite first zero of $f$ or $g'$. Now it remains to select a parameter for which both vanish at that first radius.

\smallskip\noindent\emph{A common first zero.}
For $a\in I\ed[-2,-1-\varepsilon]$, let $b(a)$ be the first positive radius at which either $f_a$ or $g'_a$ vanishes. The preceding argument shows that $b(a)<\infty$ and that both functions are positive on $(0,b(a))$. Define
\[
 \begin{aligned}
 A&\ed\{a\in I:f_a(b(a))=0,\quad g'_a(b(a))>0\},\\
 B&\ed\{a\in I:g'_a(b(a))=0,\quad f_a(b(a))>0\}.
 \end{aligned}
\]

Next we show that both sets are open relative to $I$.

If $f$ vanishes first, we fix $a\in A$ and write $b=b(a)$. By \eqref{div},
\[
 \int_0^b s g(s)\dd s=-bf(b)=0.
\]
If $g(b)\le0$, the property $g'>0$ would give $g(r)<g(b)\le0$ for $0<r<b$, making this integral negative. Hence $g(b)>0$. The first equation in \eqref{ode} now gives $f'(b)=-g(b)<0$.

If $g'$ vanishes first, since $g'(r)>0$ for $0<r<b$ and $g'(b)=0$, its left derivative at $b$ satisfies $g''(b)\le0$. Then \eqref{ode}$_2$ gives $g''(b)=g^2(b)-1$. It remains to exclude $g''(b)=0$. Suppose equality holds. Then $g^2(b)=1$, so the right-hand side of \eqref{ode}$_2$ factors as
\[
 g^2(r)-1=\bigl(g(r)+g(b)\bigr)\bigl(g(r)-g(b)\bigr).
\]
Set $w(r)\ed g(r)-g(b)$. Since $w'=g'$ and $g'(b)=0$, the same equation gives the homogeneous linear initial-value problem
\[
 \left\{
 \begin{aligned}
 w''+\left(\frac{1}{r}-f(r)\right)w'-\bigl(g(r)+g(b)\bigr)w&=0,\\
 w(b)=w'(b)&=0.
 \end{aligned}
 \right.
\]
Both coefficients are continuous near $b$ because $b>0$ and the profiles are smooth there. The zero function solves this problem, so uniqueness gives $w\equiv0$ on a neighborhood of $b$. In particular, $g'=w'=0$ just to the left of $b$, contradicting $g'(r)>0$ for $0<r<b$. Hence $g''(b)<0$.

\smallskip\noindent\emph{Persistence under a change of $a$.}
For $a\in A$, we have $f_a'(b)<0$ and $g'_a(b)>0$. Thus we may continue the solution to some $R>b$ so close to $b$ that
\[
 f_a(R)<0,\qquad g'_a(r)>0\quad\text{for all}\q 0<r\le R.
\]
We claim that $f_{\tilde a}$ still vanishes first when $\tilde a\in I$ is sufficiently close to $a$. By Lemma~\ref{dep}, $f_{\tilde a}(R)\to f_a(R)<0$ as $\tilde a\to a$. It remains to show that $g'_{\tilde a}$ stays positive up to $R$.

We first bound $g'_a(r)$ from below in terms of $r$. By \eqref{smo} and \eqref{ini},
\[
 \lim_{r\to0^+}\frac{g'_a(r)}{r}
 =g''_a(0)=\frac{a^2-1}{2}>0.
\]
Since $g'_a(r)>0$ for $0<r\le R$, the quotient extends to a positive continuous function on $[0,R]$. Its minimum $m$ is positive. Thus $g'_a(r)\ge mr$ throughout $(0,R]$.

We now compare the perturbation with this lower bound. Take all supremum norms on $[0,R]$. By Lemma~\ref{dep}, $g_{\tilde a}\to g_a$ uniformly, so $\|g_a\|_\infty$ and $\|g_{\tilde a}\|_\infty$ have a common upper bound $M$ for $\tilde a$ near $a$. Subtracting the second equations in \eqref{ax}, as in the proof of Lemma~\ref{dep}, gives
\[
 |g'_{\tilde a}(r)-g'_a(r)|
 \le r\int_0^1 6M s\,\|g_{\tilde a}-g_a\|_\infty\dd s
 =3Mr\|g_{\tilde a}-g_a\|_\infty .
\]
Choose $\tilde a$ close enough to $a$ that $3M\|g_{\tilde a}-g_a\|_\infty<\frac{m}{2}$. Then, for every $0<r\le R$,
\[
 g'_{\tilde a}(r)\ge g'_a(r)-|g'_{\tilde a}(r)-g'_a(r)|
 \ge mr-\frac{mr}{2}=\frac{mr}{2}>0 .
\]
On the other hand, $f_{\tilde a}$ is positive near the axis and $f_{\tilde a}(R)<0$. It therefore vanishes somewhere in $(0,R)$ while $g'_{\tilde a}$ is still positive. Hence $\tilde a\in A$.

For $a\in B$, we have $g''_a(b)<0$ and $f_a(b)>0$. Choose $R>b$ close enough that $g'_a(R)<0$ and $f_a(r)>0$ for $0<r\le R$. Now $\frac{f_a(r)}{r}$ extends continuously to $r=0$ with value $-\frac{a}{2}>0$ by \eqref{ax} and \eqref{ini}. The same positive-minimum argument gives $g'_{\tilde a}(R)<0$ and $f_{\tilde a}>0$ on $(0,R]$ for all nearby $\tilde a\in I$. Since $g'_{\tilde a}$ starts positive, it vanishes first. Thus $B$ is also relatively open.

The endpoint calculations give $-2\in A$ and $-1-\varepsilon\in B$. Since $I$ is connected, the disjoint nonempty relatively open sets $A$ and $B$ cannot cover $I$. Choose $a_*\in I\setminus(A\cup B)$ and set $b=b(a_*)$. At least one profile vanishes at $b$ by definition. Either profile vanishing alone would put $a_*$ in $A$ or $B$. Hence
\[
 f_{a_*}(b)=g'_{a_*}(b)=0,\qquad
 f_{a_*}(r)>0,\quad g'_{a_*}(r)>0\quad\text{for all}\q 0<r<b.
\]

\end{proof}

\subsection{Rescaling, flux and gradient growth}
\begin{proof}[Proof of Theorem~\ref{main}]
Let $\tilde{f},\tilde{g}$ and $b$ be the profiles and radius given by Lemma~\ref{hit}. To place the common zero at the wall of the unit pipe, set
\be\l{sc}
 f(r)\ed b\tilde{f}(br),\qquad g(r)\ed b^2\tilde{g}(br),\qquad C_0\ed b^4 .
\ee
Then direct calculation shows
\bn
f'+\frac{f}{r}&=b^2\left\{\tilde{f}'(br)+\frac{\tilde{f}(br)}{br}\right\}=-g(r),\\
 g''+\left(\frac{1}{r}-f\right)g'
 &=b^4\Biggl\{\tilde{g}''(br)+\left(\frac{1}{br}-\tilde{f}(br)\right)\tilde{g}'(br)\Biggr\}
 =g^2-b^4=g^2-C_0 .
\en
At the wall $f(1)=b\tilde{f}(b)=0$ and $g'(1)=b^3\tilde{g}'(b)=0$. Both $f$ and $g'$ remain positive for $0<r<1$.

Define the velocity by \eqref{ans} with the profiles in \eqref{sc} and the pressure by \eqref{ode}. The radial equations give \eqref{ns}, the two wall identities give \eqref{bc}, and Lemma~\ref{dep} gives smoothness across the axis. Evaluating \eqref{div} at $r=1$ and using $f(1)=0$ gives
\be\l{mom}
 \int_0^1 sg(s)\dd s=-f(1)=0 .
\ee
Hence the flux through every cross-section is $\Phi(z)=2\pi z\int_0^1 sg(s)\dd s=0$.
The velocity gradient in the orthonormal cylindrical frame is
\[
 \nabla \bm{u}=
 \begin{pmatrix}f'&0&0\\0&\frac{f}{r}&0\\zg'&0&g\end{pmatrix}.
\]
All four profiles $f',\frac{f}{r},g',g$ are bounded on $[0,1]$, giving the upper bound in \eqref{gr}. At $r=\frac{1}{2}$ we have $|\partial_r u_z|=g'\left(\frac{1}{2}\right)|z|$ with $g'\left(\frac{1}{2}\right)>0$, giving the matching lower bound. The velocity is nonzero since $f>0$ inside the pipe.
\end{proof}

\subsection{A lower bound for the pressure parameter}
We now derive a necessary condition on the axial pressure parameter $C_0=-\partial_z^2p$ for a nonzero profile in the unit pipe.

\begin{lemma}\l{kb}
If a nonzero velocity of the form \eqref{ans} solves \eqref{ode} and satisfies \eqref{wall}, then $C_0\ge\frac{32}{9}$.
\end{lemma}
\begin{proof}
For any regular profile satisfying \eqref{wall}, the condition $f(1)=0$ in \eqref{div} gives \eqref{mom}. Evaluating \eqref{id} at $r=1$ and using $f(1)=g'(1)=0$ also gives
\be\l{msq}
 \int_0^1 sg^2(s)\dd s=\frac{C_0}{4}.
\ee
Combining \eqref{div} and \eqref{msq} with the Cauchy--Schwarz inequality gives
\be\l{eg0}
 |f(r)|\le\frac{1}{r}\left(\int_0^r s\dd s\right)^{\frac{1}{2}}
 \left(\int_0^r sg^2\dd s\right)^{\frac{1}{2}}
 \le\frac{\sqrt{C_0}}{2\sqrt2}.
\ee
Equation \eqref{e0} gives
\[
 (rg')'=rg''+g'=rfg'+r(g^2-C_0).
\]
Multiplying by $g$ and integrating by parts on $[0,1]$ gives
\be\l{eg1}
 \bigl[s g(s)g'(s)\bigr]_0^1-\int_0^1 s(g')^2\dd s
 =\int_0^1 sfgg'\dd s+\int_0^1 sg^3\dd s-C_0\int_0^1 sg\dd s .
\ee
The boundary term vanishes since $g'(1)=0$ by \eqref{wall} and $g$ is regular at the axis, with $g'(0)=0$ by \eqref{smo}. The last integral vanishes by \eqref{mom}.
Similarly, $(sf)'=-sg$ by \eqref{ode}, and $[s f(s)g^2(s)]_0^1=0$ by \eqref{wall} and \eqref{smo}. Hence
\be\l{eg2}
 \int_0^1 sg^3\dd s=-\int_0^1(sf)'g^2\dd s
 =-[s f(s)g^2(s)]_0^1+2\int_0^1 sfgg'\dd s=2\int_0^1 sfgg'\dd s .
\ee
Therefore, we infer from \eqref{eg1} and \eqref{eg2} that
 \be\l{eg2.5}
 \int_0^1 s(g')^2\dd s=-3\int_0^1 sfgg'\dd s.
 \ee
To estimate the right hand side of \eqref{eg2.5}, we first notice the zero mean in \eqref{mom} gives
\be\l{eg3}
\int_0^1s(g-g(1))^2\dd s=\int_0^1sg^2\dd s+\frac{g^2(1)}{2}.
\ee
For $0<r\le1$, Cauchy--Schwarz applied to $\int_r^1(\sqrt s\,g'(s))\,s^{-\frac{1}{2}}\dd s$ yields
\be\l{eg4}
 |g(r)-g(1)|^2\le\log\left(\frac{1}{r}\right)\int_r^1 s(g')^2\dd s.
\ee
Since $\int_0^1 s\log\left(\frac{1}{s}\right)\dd s=\frac{1}{4}$, we obtain
\[
\int_0^1sg^2\dd s\le\frac{1}{4}\int_0^1s(g')^2\dd s.
\]
by combining \eqref{eg3} and \eqref{eg4}. Consequently one deduce from \eqref{eg2.5} that
\[
 \int_0^1s(g')^2\dd s
 \le 3\|f\|_\infty
 \left(\int_0^1sg^2\dd s\right)^{\frac{1}{2}}
 \left(\int_0^1s(g')^2\dd s\right)^{\frac{1}{2}}
 \le \frac{3}{2}\|f\|_\infty\int_0^1s(g')^2\dd s .
\]
The common integral is positive: a constant $g$ would be zero by \eqref{mom}, and then $f=0$ by \eqref{div}. Recalling \eqref{eg0}, one gives $1\le\frac{3\|f\|_\infty}{2}\le\frac{3\sqrt{C_0}}{4\sqrt{2}}$, which yields the claim after squaring.
\end{proof}

In particular, taking $C_0=1$ at unit radius rules out a nonzero profile. For the rescaled solution in \eqref{sc}, the lemma gives $b^4\ge\frac{32}{9}$.

\section{Numerical profile and streamlines}\l{Sec3}
In this section, we compute numerical approximations to the shooting parameters $a$ and $b$ and use them to determine the corresponding values of $g(0)$ and $C_0$ for the unit pipe.

The Wolfram Language script \texttt{pipe-shooting.wl} is given in Appendix~\ref{code}. For each trial value $a=\tilde{g}(0)$, the script integrates the normalized radial system ($C_0=1$) in first-order form, with $\tilde{g}'$ carried as a third unknown. To avoid the singular factors $\frac{1}{r}$ at the axis, the integration starts at $\delta=10^{-6}$ with the truncated Taylor data
\[
 \tilde{f}(\delta)=-\frac{a\delta}{2}-\frac{c\delta^3}{4},\qquad
 \tilde{g}(\delta)=a+c\delta^2,\qquad
 \tilde{g}'(\delta)=2c\delta,\qquad
 c\ed\frac{a^2-1}{4}.
\]
These coefficients follow from \eqref{div} and \eqref{ini}. The routine \texttt{NDSolveValue} integrates up to $r=4$ and returns interpolating functions. For each trial radius $b$, the shooting residual is the pair $(\tilde{f}(b),\tilde{g}'(b))$. Starting from $(a,b)=(-1.95,3.57)$, \texttt{FindRoot} adjusts both parameters to make this pair vanish. The option \texttt{StepMonitor} records the parameters after each shooting step. Both solvers use a working precision of $40$ decimal digits.

The run in Mathematica~11.3 records four shooting steps and gives
\[
 \begin{aligned}
 a_*&\simeq-1.95049881969, & b&\simeq3.56926094629,\\
 g(0)=b^2a_*&\simeq-24.8486209954, & C_0=b^4&\simeq162.298012087 .
 \end{aligned}
\]
The two computed unit-wall residuals are below $10^{-30}$ in absolute value for this truncated initial-value problem. As a separate check on the axis truncation, reducing $\delta$ to $10^{-7}$ changes the computed $a_*$ and $b$ by approximately $2.7\times10^{-13}$ and $5.0\times10^{-12}$, respectively. The script also evaluates the unit-pipe profiles via \eqref{sc}, finds the zero of $g$ at $r_{\rm t}\simeq0.60707523$, and generates the profiles and streamlines in Figure~\ref{fig}, which are included as vector graphics exported from Mathematica. The existence of the solution follows from Lemma~\ref{hit}.

On an interior streamline, with the dot denoting differentiation along the velocity field,
$\dot r=f(r)>0$, $\dot\theta=0$ and $\dot z=zg(r)$. The particle therefore stays in a fixed meridional plane and moves toward larger radii. By the product rule and incompressibility,
\be\l{str}
 \frac{\dd}{\dd t}\{zrf(r)\}
 =\dot z\,rf+z(rf)'\dot r
 =(zg)rf+z(-rg)f=0 .
\ee
A streamline through $(r_0,z_0)$ consequently has the graph
\[
 z(r)=z_0\,\frac{r_0 f(r_0)}{r f(r)},\qquad 0<r<1.
\]
By Lemma~\ref{hit} and the rescaling \eqref{sc}, $g$ is strictly increasing on $[0,1]$. Together with \eqref{mom}, this gives
\[
 \frac{g(0)}{2}<\int_0^1 sg(s)\dd s=0<\frac{g(1)}{2}.
\]
Thus $g$ has a unique zero $r_{\rm t}$ in $(0,1)$ (numerically $0.60708$). The computation is implemented in lines 45--46 of Appendix~\ref{code}. Since $(rf)'=-rg$, the denominator $rf$ increases up to $r_{\rm t}$ and then decreases. For $z_0>0$ the streamline descends to a minimum at $r_{\rm t}$ and then rises. For $z_0<0$ it rises to a maximum and then descends. For $z_0=0$ it stays in the midplane. Thus changing the initial height scales the entire graph in \eqref{str} vertically while preserving the turning radius.

\begin{figure}[htbp]
\centering
\IfFileExists{pipe-mathematica-profiles.pdf}{%
  \includegraphics[width=.48\textwidth]{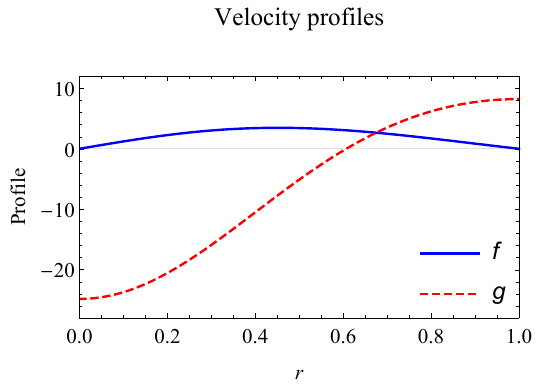}%
}{%
  \fbox{\parbox[b][.32\textwidth][c]{.44\textwidth}{\centering
    Velocity profiles\\[2pt]\small Figure file unavailable}}%
}\hfill
\IfFileExists{pipe-mathematica-streamlines.pdf}{%
  \includegraphics[width=.48\textwidth]{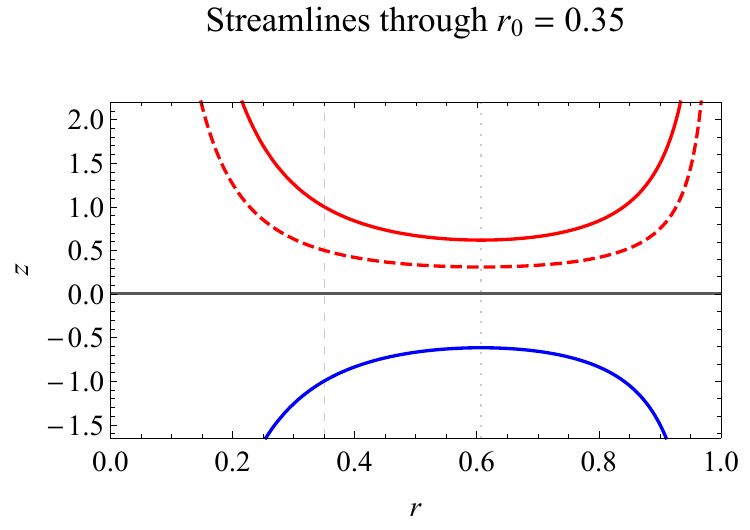}%
}{%
  \fbox{\parbox[b][.32\textwidth][c]{.44\textwidth}{\centering
    Streamlines\\[2pt]\small Figure file unavailable}}%
}
\caption{The unit-pipe solution. At left, $g$ changes sign at $r_{\rm t}\simeq0.60708$. At right, the four streamlines pass through $r_0=0.35$ at heights $1,\ \frac{1}{2},\ 0,\ -1$ (top to bottom). Follow each curve from left to right. The dotted vertical line marks the common turning radius of the three curves off the midplane.}\l{fig}
\end{figure}

\section{Discussions on the planar strip and the circular pipe}\l{strip}
Although the three-dimensional axisymmetric, swirl-free problem is closely analogous to the two-dimensional problem in many respects, the construction of Theorem~\ref{main} has no counterpart among axially affine flows in a planar strip.

Let $z$ be axial distance and $y\in(0,1)$ the transverse coordinate.
\par\nopagebreak
\begin{center}
\setlength{\unitlength}{1mm}
\begin{picture}(108,32)
  \put(10,5){\line(1,0){77}}
  \put(10,24){\line(1,0){77}}
  \put(5,5){\makebox(0,0){$\cdots$}}
  \put(5,24){\makebox(0,0){$\cdots$}}
  \put(92,5){\makebox(0,0){$\cdots$}}
  \put(92,24){\makebox(0,0){$\cdots$}}
  \put(98,5){\makebox(0,0)[l]{$y=0$}}
  \put(98,24){\makebox(0,0)[l]{$y=1$}}
  \put(24,5){\vector(0,1){22}}
  \put(24,30){\makebox(0,0){$y$}}
  \put(24,14.5){\vector(1,0){29}}
  \put(56,14.5){\makebox(0,0)[l]{$z$}}
\end{picture}
\end{center}
Suppose the axial velocity is of the form
\[
u_z=z g(y)+h(y)
\] 
and impose $u_y=\partial_y u_z=0$ on both walls. Incompressibility gives $\partial_y u_y=-g(y)$, and $u_y(z,0)=0$ fixes $u_y=f(y)=-\int_0^y g(s)\dd s$. At both endpoints $f=g'=h'=0$. We \textbf{claim} that such a smooth steady flow must have $g=f=0$ and $h$ must be a constant.

The momentum equation for $u_y=f(y)$ gives $\partial_y p=f''-ff'$, so
\[
 p(y,z)=f'(y)-\frac{f^2(y)}{2}+B(z)
\]
for some function $B$. Substituting $u_z=zg(y)+h(y)$ into the axial momentum equation gives
\[
 B'(z)
 =z\bigl(g''-fg'-g^2\bigr)+\bigl(h''-fh'-gh\bigr).
\]
All terms involving $h$ are independent of $z$. Differentiating with respect to $z$ shows that $g''-fg'-g^2$ is constant in $y$, since it equals $B''(z)$. Differentiating this identity with respect to $y$ and using $f'=-g$ gives
\be\l{pl}
 g'''-fg''=(2g+f')g'=gg',\qquad f'=-g .
\ee
At each flat wall, $f=g'=0$ implies $g'''=0$ by \eqref{pl}. Differentiating \eqref{pl} gives
$g^{(4)}-fg'''=(g')^2+(g+f')g''=(g')^2$.
Denoting $\mu(y)\ed \exp\left(-\int_0^y f(s)\dd s\right)$, this becomes $(\mu g''')'=\mu(g')^2$. Thus
\be\l{flat}
 \int_0^1\mu(y)(g')^2(y)\dd y=[\mu g''']_0^1=0 .
\ee
Positivity of $\mu$ gives $g'\equiv0$. Now $\int_0^1g\dd y=f(0)-f(1)=0$ gives $g=0$ and then $f=0$. With $f=g=0$, the axial momentum equation reduces to $h''(y)=B'(z)$, so $h''$ is constant. Since $h'$ vanishes on both walls, $h''=0$ and $h$ is constant. This proves the claim.

However, in the circular pipe, evaluating the axial equation in \eqref{ode} and its radial derivative at $r=1$ gives, by \eqref{wall},
\be\l{curv}
 g''(1)=g^2(1)-C_0,\qquad g'''(1)=-g''(1).
\ee
Differentiating the axial equation in \eqref{ode} with respect to $r$ and using $f'+\frac{f}{r}=-g$ gives
\[
 g'''+\left(\frac{1}{r}-f\right)\left(g''-\frac{g'}{r}\right)=gg'.
\]
Differentiating this identity and subtracting $\frac{1}{r}$ times the identity itself gives
\be\l{foi}
 g^{(4)}-fg'''-\frac{3}{r}\left(\frac{1}{r}-f\right)
 \left(g''-\frac{g'}{r}\right)=(g')^2.
\ee
For the pipe profile $f$, the integrating factor $\mu(r)=\exp\left(-\int_0^r f(s)\dd s\right)$ satisfies $\mu'=-f\mu$. Differentiating the polynomial factors gives
\[
 \left(r^3g'''-3r^2g''+3rg'\right)'
 =r^3g^{(4)}-3rg''+3g'.
\]
Then it follows that
\bn
 \frac{\dd}{\dd r}
 \left[\mu(r)\left(r^3g'''-3r^2g''+3rg'\right)\right]
 &=\mu(r)\left(r^3g^{(4)}-3rg''+3g'\right)
   -f\mu(r)\left(r^3g'''-3r^2g''+3rg'\right)\\
 &=r^3\mu(r)\left[g^{(4)}-fg'''
   -\frac{3}{r}\left(\frac{1}{r}-f\right)\left(g''-\frac{g'}{r}\right)\right]\\
 &=r^3\mu(r)(g')^2,
\en
where the last equality uses \eqref{foi} above.
The boundary contribution at the axis vanishes by regularity. At the wall, $g'(1)=0$ and \eqref{curv} give the boundary term $-4\mu(1)g''(1)$. Integrating yields
\be\l{pipe}
 \int_0^1 s^3\mu(s)(g')^2(s)\dd s=-4\mu(1)g''(1).
\ee
For the numerical profile given in Section \ref{Sec3}, we have $g(1)\simeq8.22155$ and $C_0\simeq162.29801$. Substitution in \eqref{curv} gives $g''(1)\simeq-94.704$ and $g'''(1)\simeq94.704$.

At the pipe axis, evenness of $g$ gives $g'''(0)=0$. At the outer wall, the term $\frac{g'}{r}$ in the radial diffusion contributes $g''(1)$ upon differentiation, as in \eqref{curv}. Since $g'>0$ in the constructed flow, the integral in \eqref{pipe} is strictly positive, consistently with $g''(1)<0$.

\section{Higher powers of the axial coordinate}\l{powers}

In this section, we ask whether the axial velocity in the construction \eqref{ans}, which is linear in $z$, can be replaced by a polynomial of higher degree in $z$ with radial coefficients. In other words, can an analogous construction yield a steady solution with polynomial growth of degree greater than one in the axial direction? 

We first consider the pure quadratic ansatz $u_z(r,z)=z^2g(r)$. Incompressibility then gives
\be\l{ur}
 u_r(r,z)=-\frac{2z}{r}\int_0^r s g(s)\dd s .
\ee
For the pure quadratic trial one can already see the obstruction by parity. Here $u_r$ is odd in $z$, $u_z$ is even, and $\Omega\ed \frac{\partial_z u_r-\partial_r u_z}{r}$ has the form $z^2h(r)+j(r)$ with $h=-\frac{g'}{r}$. Its transport $u_r\p_r\Omega+u_z\p_z\Omega$ is odd in $z$, whereas its diffusion 
\[
\p_r^2\Omega+\frac{3\p_r\Omega}{r}+\p_z^2\Omega
\]
is even. Equality therefore forces the diffusion to vanish. Substituting $\Omega=z^2h(r)+j(r)$ into the diffusion term gives
\[
 0=z^2\left(h''+\frac{3h'}{r}\right)+j''+\frac{3j'}{r}+2h .
\]
Here the term $2h$ comes from $\partial_z^2\Omega$ and is independent of $z$. The coefficient of $z^2$ therefore yields
\[
 h''+\frac{3h'}{r}=0,\qquad
 (r^3h')'=r^3\left(h''+\frac{3h'}{r}\right)=0
 \qquad\text{for}\q 0<r<1.
\]
Thus $r^3h'(r)\equiv h'(1)$. Integrating from $1$ to $r$ gives
\be\l{hr}
 h(r)=h(1)+h'(1)\int_1^r\frac{\dd s}{s^3}
     =h(1)+\frac{h'(1)}{2}\left(1-\frac{1}{r^2}\right).
\ee
To control $h$ near $r=0$, fix $z=1$ and restrict the axial velocity to the line $x_2=0$. Since $u_z=z^2g(r)$ and $r=|x_1|$ on this line, we have $u_z(x_1,0,1)=g(|x_1|)$ in Cartesian coordinates. The function on the left is smooth, and the expression on the right shows that it is even in $x_1$. Its derivative at $x_1=0$ is therefore zero. For $x_1\ge0$ this function agrees with $g(x_1)$, so $g'(0)=0$. Consequently,
\[
 \lim_{r\searrow0}h(r)
 =-\lim_{r\searrow0}\frac{g'(r)-g'(0)}{r}
 =-g''(0).
\]
In particular, $r^2h(r)\to0$ as $r\searrow0$. Multiplying \eqref{hr} by $r^2$ and letting $r\searrow0$ gives
\[
 0=\lim_{r\searrow0}\left[r^2h(1)+\frac{h'(1)}{2}(r^2-1)\right]
  =-\frac{h'(1)}{2}.
\]
Thus $h'(1)=0$ and \eqref{hr} reduces to $h(r)=h(1)$.

At $r=1$, the vorticity is azimuthal and thus tangent to the wall. The vorticity condition in \eqref{bc} forces it to vanish there, so
\[
 \Omega(1,z)=z^2h(1)+j(1)=0\qquad\text{for every }z\in\R.
\]
In particular, $h(1)=0$. Therefore $h\equiv0$ and, since $h=-\frac{g'}{r}$, we have $g'=0$. For constant $g$, the radial velocity formula \eqref{ur} gives
\[
 u_r(r,z)=-zrg.
\]
The impermeability condition $u_r(1,z)=0$ for every $z$ then gives $g=0$.

Adding a term linear in $z$ to $u_z$ introduces an odd part into $u_z$ and, by incompressibility, a $z$-independent part into $u_r$. The transport and diffusion terms can then contain both even and odd parts, so the preceding parity argument no longer applies. In fact, the following theorem rules out any axial velocity that is a polynomial in $z$ of degree greater than one under the same flow and boundary conditions.

\begin{thm}\l{poly}
Let $\bm{u}$ be a smooth stationary axisymmetric swirl-free solution of \eqref{ns} in the unit pipe, smooth up to the wall and satisfying \eqref{bc}. If $u_z(r,z)$ is a finite polynomial in $z$ with radial coefficients, its degree is at most one. 
\end{thm}

\begin{proof}
In the physical radius $r$, define the streamfunction by
\[
 \psi(r,z)\ed \int_0^r s u_z(s,z)\dd s .
\]
Then $\frac{\partial_r\psi}{r}=u_z$, and incompressibility and axis regularity give $ru_r=-\partial_z\psi$. Thus $\psi(0,z)=0$, and impermeability gives $(\partial_z\psi)(1,z)=0$. In particular, the flux $2\pi\psi(1,z)$ is constant and may be nonzero.

For $r>0$ the azimuthal vorticity and its quotient by $r$ are
\be\l{eoO}
 \omega_\theta\ed\partial_z u_r-\partial_r u_z,\qquad
 \Omega\ed\frac{\omega_\theta}{r}
 =-\frac{1}{r}\partial_r\left(\frac{\partial_r\psi}{r}\right)
  -\frac{\partial_z^2\psi}{r^2}.
\ee
Taking the azimuthal component of the curl of \eqref{ns} gives
\[
 (u_r\partial_r+u_z\partial_z)\omega_\theta-\frac{u_r}{r}\omega_\theta
 =\left(\partial_r^2+\frac{1}{r}\partial_r+\partial_z^2-\frac{1}{r^2}\right)\omega_\theta.
\]
Substituting $\omega_\theta=r\Omega$ cancels the stretching term. Dividing by $r$ and using the streamfunction identities gives
\be\l{vort}
 -\frac{\partial_z\psi}{r}\partial_r\Omega+\frac{\partial_r\psi}{r}\partial_z\Omega
 =\partial_r^2\Omega+\frac{3}{r}\partial_r\Omega+\partial_z^2\Omega.
\ee

Suppose that $u_z$ has degree $m\ge2$ in $z$. The integral defining $\psi$ integrates each radial coefficient of $u_z$ and hence gives a polynomial of degree at most $m$. Let $F(r)$ be its coefficient of $z^m$. Since $\partial_r z^m=0$, for $r>0$ we have
\bn
 \psi(r,z)&=F(r)z^m+\text{terms of degree at most }m-1,\\
 u_z(r,z)&=\frac{\partial_r\psi(r,z)}{r}
          =\frac{F'(r)}{r}z^m+\text{terms of degree at most }m-1.
\en
The coefficient $\frac{F'(r)}{r}$ is therefore not identically zero. From $\psi(0,z)=0$ and the constancy of $\psi(1,z)$, we have $F(0)=F(1)=0$.

In \eqref{eoO}, the term $-\frac{\partial_z^2\psi}{r^2}$ in $\Omega$ has degree at most $m-2$ in $z$. The coefficient of $z^m$ in $\Omega$ thus comes from the radial term:
\be\l{maino}
 -\frac{1}{r}\partial_r\left(\frac{\partial_r(F(r)z^m)}{r}\right)
 =-\frac{1}{r}\left(\frac{F'}{r}\right)'z^m.
\ee
Differentiating the displayed term and the lower-degree terms gives
\bn
 \partial_r\Omega
 &=-\left[\frac{1}{r}\left(\frac{F'}{r}\right)'\right]'z^m
   +\text{terms of degree at most }m-1,\\
 \partial_z\Omega
 &=-\frac{m}{r}\left(\frac{F'}{r}\right)'z^{m-1}
   +\text{terms of degree at most }m-2.
\en
The highest-degree terms in $\partial_z\psi$ and $\partial_r\psi$ are $mFz^{m-1}$ and $F'z^m$, respectively. Multiplying these terms by the corresponding terms above gives
\bn
 -\frac{\partial_z\psi}{r}\,\partial_r\Omega
 &=\frac{mF}{r}\left[\frac{1}{r}\left(\frac{F'}{r}\right)'\right]'z^{2m-1}
   +\text{lower-degree terms},\\
 \frac{\partial_r\psi}{r}\,\partial_z\Omega
 &=-\frac{mF'}{r^2}\left(\frac{F'}{r}\right)'z^{2m-1}
   +\text{lower-degree terms}.
\en
In either product, taking a lower-degree term from at least one factor reduces the total degree to at most $2m-2$. On the right-hand side of \eqref{vort}, the radial derivatives preserve the degree bound $m$ and the second axial derivative lowers it to $m-2$. Since $2m-1>m$, the two displayed coefficients of $z^{2m-1}$ must sum to zero, which gives
\be\l{top}
 F\left[\frac{1}{r}\left(\frac{F'}{r}\right)'\right]'
 -\frac{F'}{r}\left(\frac{F'}{r}\right)'=\frac{\dd}{\dd r}\left[\frac{F}{r}\left(\frac{F'}{r}\right)'
                       -\left(\frac{F'}{r}\right)^2\right]=0.
\ee
Thus the expression in brackets is therefore constant on $(0,1)$. It extends continuously to $r=1$, where the first term vanishes because $F(1)=0$ and the second term equals $-(F')^2(1)$. Consequently,
\[
 \frac{F}{r}\left(\frac{F'}{r}\right)'
 -\left(\frac{F'}{r}\right)^2=-(F')^2(1),\qquad 0<r\le1.
\]
If $F'(1)=0$, then on any interval where $F\ne0$ the quotient rule gives
\[
 \left(\frac{F'}{rF}\right)'
 =\frac{r}{F^2}\left[
    \frac{F}{r}\left(\frac{F'}{r}\right)'
    -\left(\frac{F'}{r}\right)^2\right]=0.
\]
Thus $F'=crF$ for some constant $c$ on each such component, so $F$ is a nonzero multiple of $\exp\left(\frac{cr^2}{2}\right)$ there. This expression has a nonzero limit at every finite endpoint, whereas continuity and $F(0)=F(1)=0$ force $F$ to vanish at the endpoints of each component. Consequently $F'(1)\ne0$.

Since $F'(1)\ne0$, there are no zeros of $F$ immediately to the left of $1$. Since $F(0)=0$, there is a largest zero $r_0$ in $[0,1)$. On $(r_0,1)$, we have $F(r)\ne0$, and we deduce by \eqref{top} that
\bn
 \left[\frac{1}{rF}\left(\frac{F'}{r}\right)'\right]'=\frac{F\left[\frac{1}{r}\left(\frac{F'}{r}\right)'\right]'
          -\frac{F'}{r}\left(\frac{F'}{r}\right)'}{F^2}=0,\qquad r_0<r<1.
\en
Hence 
\be\l{enw}
\left(\frac{F'}{r}\right)'=\lambda rF\q\text{on}\q r\in(r_0,1)
\ee
for some constant $\lambda$. Multiplying by $F$ and integrating by parts yields
\[
 \lambda\int_{r_0}^1 sF^2(s)\dd s
 =\left[\frac{F(s)F'(s)}{s}\right]_{r_0}^1
  -\int_{r_0}^1\frac{(F')^2(s)}{s}\dd s
 =-\int_{r_0}^1\frac{(F')^2(s)}{s}\dd s<0.
\]
The boundary term vanishes because $F(r_0)=F(1)=0$ and $\frac{F'}{r}$ is regular at the axis. In particular $\lambda<0$. At $r=1$, the equation $\left(\frac{F'}{r}\right)'=\lambda rF$ gives \be\l{enw1}
F''(1)-F'(1)=0.
\ee

Recalling the boundary condition \eqref{bcc}, the vorticity condition at the wall is $\Omega(1,z)=0$ for all $z$. Hence $\partial_z\Omega=\partial_z^2\Omega=0$ there. Since $(\partial_z\psi)(1,z)=0$, evaluating \eqref{vort} at $r=1$ gives
\[
 (\partial_r^2\Omega)(1,z)+3(\partial_r\Omega)(1,z)=0 \qquad\text{for}\q z\in\R.
\]
Recalling \eqref{maino}, substitute the degree-$m$ term
$-\frac{z^m}{r}\left(\frac{F'}{r}\right)'$ of $\Omega$ into
$(\partial_r^2\Omega)(1,z)+3(\partial_r\Omega)(1,z)$. Evaluating
at $r=1$ after differentiation gives
\bn
 0&=(\partial_r^2\Omega)(1,z)+3(\partial_r\Omega)(1,z)\\
  &=-z^m\left.
    \left(\partial_r^2+3\partial_r\right)
    \left[\frac{1}{r}\left(\frac{F'}{r}\right)'\right]
    \right|_{r=1}
    +\text{terms of degree at most }m-1.
\en
Since this identity holds for every $z$, the coefficient of $z^m$ must vanish. Thus
\[
 \left.
 \left(\partial_r^2+3\partial_r\right)
 \left[\frac{1}{r}\left(\frac{F'}{r}\right)'\right]
 \right|_{r=1}=0.
\]

However, in view of \eqref{enw} and \eqref{enw1}, we have
\[
\left.\left(\partial_r^2+3\partial_r\right)
 \left[\frac{1}{r}\left(\frac{F'}{r}\right)'\right]
 \right|_{r=1}=\lambda\bigl(F''(1)+3F'(1)\bigr)=4\lambda F'(1)\ne0.
\]
This contradiction proves the theorem.
\end{proof}

For a $z$-independent axial profile, incompressibility gives $u_r=0$, and radial momentum gives $\p_rp=0$. Hence $u_z'' +\frac{u_z'}{r}=\p_zp$ is a constant. Integrating $(ru_z')'=r\p_zp$ from axis to wall and using $u_z'(1)=0$ yields $\p_zp=0$ and $u_z$ constant. 

The exponent one is exceptional because the highest transport degree $2m-1$ then equals the diffusion degree $m$. Their coefficients balance in the interior, precisely as in \eqref{ode}.

\section*{Acknowledgement}
The first author thanks Professors X.~Pan and J.~Yang for helpful discussions on related topics during the preparation of \cite{LPY}.

\section*{Declaration on the use of AI}
During the preparation of this manuscript, the authors used OpenAI tools to assist with manuscript review, language polishing, and code development for the numerical computations. The authors declare that the main ideas and key mathematical arguments of this work were developed by the authors themselves. The authors take full responsibility for the contents of this work.

\appendix
\section{Mathematica code for the numerical shooting}\l{code}

The code below is also available as the companion file \texttt{pipe-shooting.wl}. In a Mathematica notebook, evaluate \verb|Get["pipe-shooting.wl"]| with the project folder set as the working directory. The script prints the shooting iterates and the numerical parameters and stores the plots in \verb|pipeResult["ProfilePlot"]| and \verb|pipeResult["StreamlinePlot"]|. To repeat the axis truncation check, evaluate \verb|pipeShooting[1/10^7]|.

\begingroup
\setcounter{codeline}{0}
\makeatletter
\let\pipe@verbatim\@verbatim
\def\@verbatim{%
  \pipe@verbatim
  \advance\leftskip by 2.5em\relax
  \everypar\expandafter{\the\everypar\everypar{\pipe@codeline}\pipe@codeline}%
}
\def\pipe@codeline{%
  \stepcounter{codeline}%
  \llap{\makebox[2.5em][l]{\normalfont\scriptsize\thecodeline}}%
}
\def\verbatim@font{\normalfont\small\ttfamily}
\makeatother
\begin{verbatim}
(* Run with Get["pipe-shooting.wl"] from this directory. *)
(* Access the plots with pipeResult["ProfilePlot"] and
   pipeResult["StreamlinePlot"]. *)
ClearAll[pipeShooting];

pipeShooting[r0_: 1/10^6] := Module[
  {wp = 40, rMax = 4, r, f, g, v, a, b,
   solve, wallF, wallV, root, step = 0, aStar, bStar,
   fTilde, gTilde, vTilde, fUnit, gUnit, rTurn, residual,
   start = 7/20, streamline, profilePlot, streamlinePlot, digits},

  solve[aa_?NumericQ] := solve[aa] = Module[{axis, c},
    (* Use the stored trial value exactly in the initial data. *)
    axis = Rationalize[aa, 0];
    c = (axis^2 - 1)/4;
    NDSolveValue[
      {f'[r] == -f[r]/r - g[r], g'[r] == v[r],
       v'[r] == (f[r] - 1/r) v[r] + g[r]^2 - 1,
       f[r0] == -axis r0/2 - c r0^3/4,
       g[r0] == axis + c r0^2, v[r0] == 2 c r0},
      {f, g, v}, {r, r0, rMax},
      WorkingPrecision -> wp, AccuracyGoal -> 25,
      PrecisionGoal -> 25, MaxSteps -> Infinity]
  ];

  wallF[aa_?NumericQ, bb_?NumericQ] := solve[aa][[1]][bb];
  wallV[aa_?NumericQ, bb_?NumericQ] := solve[aa][[3]][bb];

  digits[x_, n_] := ToString[NumberForm[x, n], OutputForm];

  root = FindRoot[
    {wallF[a, b] == 0, wallV[a, b] == 0},
    {{a, N[-39/20, wp]}, {b, N[357/100, wp]}},
    WorkingPrecision -> wp, AccuracyGoal -> 14, PrecisionGoal -> 14,
    StepMonitor :> Print[
      "Step ", ++step, ": a = ", digits[a, 16], ", b = ", digits[b, 16]]
  ];

  {aStar, bStar} = {a, b} /. root;
  {fTilde, gTilde, vTilde} = solve[aStar];

  fUnit[x_?NumericQ] := bStar fTilde[bStar x];
  gUnit[x_?NumericQ] := bStar^2 gTilde[bStar x];
  residual = {fUnit[1], bStar^3 vTilde[bStar]};
  rTurn = r /. FindRoot[gUnit[r] == 0, {r, N[3/5, wp]},
    WorkingPrecision -> wp, AccuracyGoal -> 14, PrecisionGoal -> 14];

  Print["a* = ", digits[aStar, 12], ", b = ", digits[bStar, 12]];
  Print["g(0) = ", digits[bStar^2 aStar, 12],
    ", C0 = ", digits[bStar^4, 12]];
  Print["{f(1), g'(1)} = ", N[residual, 4]];
  Print["Turning radius = ", digits[rTurn, 12]];

  profilePlot = Plot[{fUnit[r], gUnit[r]}, {r, r0/bStar, 1},
    Frame -> True, Axes -> False,
    FrameLabel -> {Style["r", Italic], "Profile"},
    PlotLabel -> "Velocity profiles",
    PlotStyle -> {Directive[Blue, AbsoluteThickness[1.6]],
      Directive[Red, Dashed, AbsoluteThickness[1.6]]},
    PlotLegends -> Placed[Style[#, Italic] & /@ {"f", "g"}, {Right, Bottom}],
    PlotRange -> {{0, 1}, {-28, 12}}, PlotRangePadding -> None,
    GridLines -> {None, {{0, GrayLevel[0.72]}}},
    BaseStyle -> {FontFamily -> "Times New Roman", FontSize -> 14},
    ImageSize -> 360, AspectRatio -> 0.55,
    ImagePadding -> {{53, 14}, {43, 30}}];

  streamline[x_?NumericQ, z0_] := If[1/100 <= x <= 99/100,
    z0 start fUnit[start]/(x fUnit[x]), Indeterminate];
  streamlinePlot = Plot[
    {streamline[r, 1], streamline[r, 1/2], 0, streamline[r, -1]},
    {r, 0, 1}, Frame -> True, Axes -> False,
    FrameLabel -> {Style["r", Italic], Style["z", Italic]},
    PlotLabel -> Row[{"Streamlines through ", Subscript[Style["r", Italic], 0],
      " = 0.35"}],
    PlotStyle -> {Directive[Red, AbsoluteThickness[1.6]],
      Directive[Red, Dashed, AbsoluteThickness[1.6]],
      Directive[GrayLevel[0.35], AbsoluteThickness[1.4]],
      Directive[Blue, AbsoluteThickness[1.6]]},
    GridLines -> {{{start, Directive[Gray, Dashed]},
      {rTurn, Directive[Gray, Dotted]}}, None},
    PlotRange -> {{0, 1}, {-33/20, 11/5}}, PlotRangePadding -> None,
    BaseStyle -> {FontFamily -> "Times New Roman", FontSize -> 14},
    ImageSize -> 360, AspectRatio -> 0.55,
    ImagePadding -> {{53, 14}, {43, 30}}];

  <|"AxisValue" -> aStar, "Radius" -> bStar,
    "UnitAxisValue" -> bStar^2 aStar, "C0" -> bStar^4,
    "WallResiduals" -> residual, "TurningRadius" -> rTurn,
    "StepCount" -> step, "ProfilePlot" -> profilePlot,
    "StreamlinePlot" -> streamlinePlot|>
];

pipeResult = pipeShooting[];

(* Export the plots used in the manuscript with:
   Export["pipe-mathematica-profiles.pdf", pipeResult["ProfilePlot"]]
   Export["pipe-mathematica-streamlines.pdf", pipeResult["StreamlinePlot"]]
*)
\end{verbatim}
\endgroup

\end{document}